\documentclass[final,12pt,nopreprintline]{elsarticle}

\journal{Linear Algebra and its Applications}

\usepackage{amsmath,amssymb,amsthm}
\usepackage{tikz}
\usepackage[hidelinks]{hyperref}

\newtheorem{theorem}{Theorem}[section]
\newtheorem{lemma}[theorem]{Lemma}
\newtheorem{proposition}[theorem]{Proposition}

\theoremstyle{definition}
\newtheorem{example}[theorem]{Example}

\newcommand{\one}{\mathbf 1}

\begin{document}

\begin{frontmatter}

\title{Asymptotically optimal edge placement for algebraic connectivity in cycle graphs}

\author[inst1]{Javier P\'erez\corref{cor1}}
\ead{javier.perez-alvaro@mso.umt.edu}

\author[inst1]{Jianru Shen}
\ead{jianru.shen@umconnect.umt.edu}

\cortext[cor1]{Corresponding author}

\affiliation[inst1]{
    organization={
                  University of Montana},
    city={Missoula},
    state={Montana},
    postcode={59812},
    country={USA}
}

\begin{abstract}
We ask where to add $p$ edges to the cycle $C_n$ to maximize its algebraic connectivity.
Each new edge adds a positive semidefinite matrix of rank one to the Laplacian, so Weyl's interlacing inequalities bound the resulting algebraic connectivity by the $(p+1)$st positive Laplacian eigenvalue of the cycle, counting multiplicity.
We first solve the corresponding placement problem on the unit circle, where we attain the interlacing bound for every $p$.
We then use the continuum solution to construct placements on $C_n$ that, for fixed $p$, come within $O(n^{-3})$ of the interlacing bound.
Setting $k=\lfloor p/2\rfloor+1$, we prove that the maximum  algebraic connectivity is $4\pi^2k^2/n^2+O(n^{-3})$ as $n\to\infty$.
For even $p$ and $2k\mid n$, we compute the coefficient of $n^{-3}$ for each placement in our construction.
We also obtain two exact results for finite cycles.
When $4\mid n$ and $n\geq8$, two perpendicular diameters form the unique optimal pair up to symmetry.
When $6\mid n$, three equally spaced diameters attain the interlacing bound.
\end{abstract}


\end{frontmatter}

\section{Introduction}

The second smallest eigenvalue of the Laplacian $L_G$ of an undirected graph $G$, denoted by $\lambda_1(G)$, is called its \emph{algebraic connectivity}, a concept introduced by Fiedler \cite{Fiedler1973}.\footnote{Throughout the paper, we index Laplacian eigenvalues starting at zero and list them in nondecreasing order, counting multiplicity.}
It is positive if and only if $G$ is connected.
It is closely related to the edge connectivity and the expansion properties of the graph.
In particular, it is small when few edges connect two large groups of vertices.
We refer to \cite{Abreu2007} for a survey of the properties of algebraic connectivity.

The algebraic connectivity also determines how quickly a network
reaches agreement.
Suppose that $n$ agents form a connected undirected graph $G$.
Each agent holds a value and exchanges information with its
neighbors at unit rate.
In the continuous-time averaging model \cite{OlfatiSaberMurray2004},
the vector $x(t)$ of agent values satisfies
\[
    \dot{x}(t)=-L_G\,x(t).
\]
All agents converge to the average of their initial values.
The slowest nonconstant mode decays as $e^{-\lambda_1(G)t}$.
Thus, increasing the algebraic connectivity improves the
worst-case rate of convergence.
Suppose we can add $p$ links to the network, each with the same cost
and exchange rate as the existing links.
Where should we place them?
The goal is to maximize $\lambda_1(G+F)$ over all sets $F$ of $p$ distinct edges absent from $G$.

The study of this problem dates back to Maas \cite{Maas1987}. 
Ghosh and Boyd \cite{ghoshboyd} proposed a convex relaxation and a greedy algorithm.
Mosk-Aoyama \cite{mosk} proved that the problem is NP-hard for general input graphs.
Kirkland et al.\ \cite{KirklandOliveiraJustel2011} established bounds on the increase in algebraic connectivity under edge addition.
More recently, Manghiuc et al.\ \cite{ManghiucPengSun2020} developed approximation algorithms for this problem.
Justel et al.\ \cite{JustelEtAl2019} compared edge augmentation algorithms on several families of graphs.
A related line of research concerns upper bounds on algebraic connectivity and its maximization over families of graphs with constraints on their size and topology \cite{GhoshBoydBounds2006,Kolokolnikov2015,OgiwaraFukamiTakahashi2017}.

Our approach is to exploit the structure of the graph to determine where to place new edges. 
We begin with the cycle, for which the Laplacian eigenvalues and eigenvectors are known explicitly.

Deng et al.\ \cite{DengChangYang2026} studied the placement of a single edge on a weighted cycle.
We consider unweighted cycles and the placement of multiple edges.

The main idea of our approach is to first solve a continuum version of the placement problem.
We replace the cycle with the unit circle and the addition of an edge with the identification of two points on the circle.
The resulting object is a metric graph, and the problem becomes one of maximizing its spectral gap through $p$ point identifications.
This connects our problem with the literature on eigenvalue inequalities under vertex identification \cite{BerkolaikoKuchment2012} and on the relationship between the spectral gap, geometry, and connectivity of metric graphs
\cite{BandLevy2017,BKKM2017,KurasovMalenovaNaboko2013}.

We show that the interlacing bound in the continuum can be attained for every $p$.
We then use the optimal continuum placements to construct placements on the discrete cycle that asymptotically attain the discrete interlacing bound.

For each fixed $p$, we give an explicit placement and determine how much it improves the algebraic connectivity. 
As the number of vertices grows, the ratio of the algebraic connectivity achieved by our placement to the largest value possible with $p$ new edges tends to one.

We illustrate why placement matters with four new edges. 
Suppose $n$ is even. 
A natural choice is to add four diameters, since they join opposite vertices, which are farthest apart on the cycle.
However, the cycle has an eigenvector $x_j=\cos(4\pi j/n)$ with eigenvalue $4\sin^2(2\pi/n)$. 
Since $x_{j+n/2}=x_j$, Merris's edge principle \cite{merris} shows that adding any number of diameters preserves this eigenvalue. 
It therefore bounds the algebraic connectivity from above. 
Dividing by $\lambda_1(C_n)=4\sin^2(\pi/n)$, we obtain an increase of at most $4\cos^2(\pi/n)<4$.

We show that four suitably placed edges give a factor tending to nine. 
More generally, for fixed \(p\), the maximum factor by which the algebraic connectivity can be increased tends to \((\lfloor p/2\rfloor+1)^2\) as \(n\to\infty\).
This factor increases with every two additional edges, while the upper bound for diameters alone remains four.

\section{An asymptotically optimal placement on the cycle}

In this section, we present our main result and describe an asymptotically optimal placement of \(p\) new edges on the cycle.

Let $G$ be a connected, undirected graph with $n$ vertices.
Its Laplacian matrix is $L_G=D_G-A_G$, where $A_G$ is the adjacency matrix and $D_G$ is the diagonal matrix of vertex degrees.
We index the eigenvalues of $L_G$ from $0$ to $n-1$ and list them in nondecreasing order, counting multiplicity,
\[
    0=\lambda_0(G)<\lambda_1(G)\le\cdots\le\lambda_{n-1}(G).
\]
The smallest positive eigenvalue, $\lambda_1(G)$, is the \emph{algebraic connectivity} of $G$.

We form the cycle $C_n$ by placing $n$ equally spaced vertices on a circle, labeling them $0,\ldots,n-1$ in cyclic order, and connecting each vertex to its two neighbors.
Our goal is to increase the algebraic connectivity of $C_n$ by adding $p$ edges.
More precisely, we want to determine
\[
    a_p(n):=\max_{|F|=p}\lambda_1(C_n+F),
\]
where $F$ ranges over all sets of $p$ distinct edges joining nonadjacent vertices of $C_n$.

Let $e_i$ be the standard basis vector with a $1$ at vertex $i$ and zeros elsewhere. 
For each new edge $e=\{u,v\}$, set $b_e=e_u-e_v$.
Adding the edge $e$ amounts to adding the rank-one matrix $b_e b_e^\top$ to the Laplacian. 
Hence
\[
    L_{C_n+F}-L_{C_n}=\sum_{e\in F}b_e b_e^\top
\]
is positive semidefinite and has rank at most $p$.
By Weyl's inequalities \cite[Sec.~4.3]{horn},
\begin{equation}\label{eq:bound}
    \lambda_1(C_n)\le\lambda_1(C_n+F)\le\lambda_{p+1}(C_n),
    \qquad p+1\le n-1.
\end{equation}
How close can we come to this upper bound by choosing where to place the $p$ new edges?

To express the bound \eqref{eq:bound} explicitly for the cycle, recall that the distinct eigenvalues of its Laplacian, in increasing order, are
\[
    2-2\cos(2\pi r/n)=4\sin^2(\pi r/n),
    \qquad r=0,\ldots,\lfloor n/2\rfloor.
\]
The eigenvalue $\lambda_0(C_n)=0$ is simple. 
For $1\le r<n/2$, each eigenvalue has multiplicity two, so
\[
    \lambda_{2r-1}(C_n)=\lambda_{2r}(C_n)=4\sin^2(\pi r/n).
\]
When $n$ is even, the largest eigenvalue $\lambda_{n-1}(C_n)=4$ is simple.

The all-ones vector spans the eigenspace for $\lambda_0(C_n)=0$.
For each integer $1\le r<n/2$, the vectors $x$ and $y$ with entries
\[
    x_j=\cos(2\pi rj/n), \qquad
    y_j=\sin(2\pi rj/n), \qquad j=0,\ldots,n-1,
\]
span the eigenspace associated with $\lambda_{2r-1}(C_n)=\lambda_{2r}(C_n)$.
When $n$ is even, the vector with entries $(-1)^j$ spans the eigenspace for $\lambda_{n-1}(C_n)=4$.

We can now write the interlacing bound \eqref{eq:bound} explicitly for the cycle graph. 
Set
$k=\lfloor p/2\rfloor+1$ and suppose $n>2k$. 
If $p=2k-2$, then $p+1=2k-1$. If $p=2k-1$, then $p+1=2k$. Since the eigenvalues at these two indices are equal, both choices of $p$ have the same upper bound,
\begin{equation}\label{eq:U}
    \lambda_{p+1}(C_n)=4\sin^2(\pi k/n).
\end{equation}
In particular, $\lambda_1(C_n)=\lambda_2(C_n)$, so adding one edge leaves the algebraic connectivity unchanged. 

Our main result shows how to place $p$ new edges on $C_n$ so that the
resulting algebraic connectivity comes within $O(n^{-3})$ of the
interlacing bound for each fixed $p$.
\begin{theorem}\label{th:main}
Fix $p\ge 2$ and set $k=\lfloor p/2\rfloor+1$. 
On $C_n$, mark the $2k$ vertices
\[
    v_j=\left\lfloor\frac{jn}{2k}+\frac12\right\rfloor,
    \qquad j=0,\ldots,2k-1.
\]
Choose any spanning tree on the even-indexed vertices
$\{v_0,v_2,\ldots,v_{2k-2}\}$ and any spanning tree on the odd-indexed vertices $\{v_1,v_3,\ldots,v_{2k-1}\}$.
 Add the edges of both trees to $C_n$.
This adds $2k-2$ edges. 
If $p$ is odd, add one more edge between any two vertices that are still nonadjacent. 
Let $G_n$ be the resulting graph.

Then, there is a constant $C_p$, depending only on $p$, such that for all sufficiently large $n$,
\[
    \lambda_{p+1}(C_n)-\frac{C_p}{n^3}
    \le \lambda_1(G_n)
    \le a_p(n)
    \le \lambda_{p+1}(C_n).
\]
In particular,
\[
    \lim_{n\to\infty} n^2 a_p(n)=4\pi^2k^2,
    \qquad
    \lim_{n\to\infty}\frac{a_p(n)}{\lambda_{p+1}(C_n)}=1.
\]
\end{theorem}

Since $n^2\lambda_1(C_n)\to 4\pi^2$, Theorem~\ref{th:main} implies that,
for each fixed $p$,
\[
    \lim_{n\to\infty}\frac{a_p(n)}{\lambda_1(C_n)}
    =\left(\left\lfloor\frac p2\right\rfloor+1\right)^2.
\]

\begin{example}
Consider the cycle $C_{30}$ and suppose we want to add eight edges to increase its algebraic connectivity.
In this case, $p=8$ and $k=5$.

We first mark ten equally spaced vertices $v_0,\ldots,v_9$ around the cycle.
We then divide the marked vertices into two groups,
\[
    \{v_0,v_2,v_4,v_6,v_8\}
    \qquad\text{and}\qquad
    \{v_1,v_3,v_5,v_7,v_9\}.
\]
We choose any spanning tree on each group and add the edges of both trees to the cycle.
Since each tree has five vertices and four edges, we add exactly eight edges.

The top row of Figure~\ref{fig:eight-edges} shows three possible
placements.
We use the same path on the even-indexed vertices in all three.
On the odd-indexed vertices, we choose a path, a star,
or a tree with one vertex of degree three.

Now suppose we want to add nine edges instead of eight.
We follow the same construction and then add one more edge between any two vertices that are still nonadjacent.
The endpoints of this ninth edge need not be marked vertices.
The bottom row of Figure~\ref{fig:eight-edges} illustrates three such placements.

\begin{figure}[htbp]
\centering
\begin{tikzpicture}[
    even tree/.style={draw=blue!75!black, thick},
    odd tree/.style={draw=red!75!black, thick, dashed},
    extra edge/.style={draw=green!50!black, very thick},
    mark label/.style={font=\small, inner sep=1pt}
]

\foreach \row/\yoffset in {0/0,1/-4.1} {

    \foreach \panel/\offset/\paneltitle in
        {1/0/Path, 2/4.25/Star, 3/8.5/Branched tree} {

        \begin{scope}[xshift=\offset cm,yshift=\yoffset cm]

            \foreach \j in {0,...,29} {
                \coordinate (c\j) at ({90-12*\j}:1.42);
            }

            \draw[gray] (c0)
                \foreach \j in {1,...,29} { -- (c\j) } -- cycle;

            \foreach \j in {0,...,29} {
                \fill[gray] (c\j) circle (0.9pt);
            }

            \foreach \j in {0,...,9} {
                \pgfmathtruncatemacro{\vertexindex}{3*\j}
                \coordinate (v\j) at (c\vertexindex);
            }

            \draw[even tree]
                (v0) -- (v2) -- (v4) -- (v6) -- (v8);

            \ifnum\panel=1
                \draw[odd tree]
                    (v1) -- (v3) -- (v5) -- (v7) -- (v9);
            \fi

            \ifnum\panel=2
                \foreach \leaf in {3,5,7,9} {
                    \draw[odd tree] (v1) -- (v\leaf);
                }
            \fi

            \ifnum\panel=3
                \draw[odd tree] (v3) -- (v1) -- (v5) -- (v7);
                \draw[odd tree] (v1) -- (v9);
            \fi

            \ifnum\row=1

                \ifnum\panel=1
                    \draw[extra edge] (c0) -- (c15);
                \fi

                \ifnum\panel=2
                    \draw[extra edge] (c4) -- (c20);
                \fi

                \ifnum\panel=3
                    \draw[extra edge] (c9) -- (c22);
                \fi

            \fi

            \foreach \j in {0,2,4,6,8} {
                \fill[blue!75!black] (v\j) circle (2pt);
            }

            \foreach \j in {1,3,5,7,9} {
                \fill[red!75!black] (v\j) circle (2pt);
            }

            \foreach \j in {0,...,9} {
                \node[mark label]
                    at ({90-36*\j}:1.70) {$v_{\j}$};
            }

            \ifnum\row=0
                \node[font=\small] at (0,2.10) {\paneltitle};
            \fi

        \end{scope}
    }
}

\end{tikzpicture}
\caption{Three placements of eight new edges on $C_{30}$ (top row) and the corresponding placements with an additional ninth edge (bottom row).
Solid blue and dashed red edges form the two trees. 
The green edge is the arbitrarily placed ninth edge.
Only the dots represent vertices.}
\label{fig:eight-edges}
\end{figure}
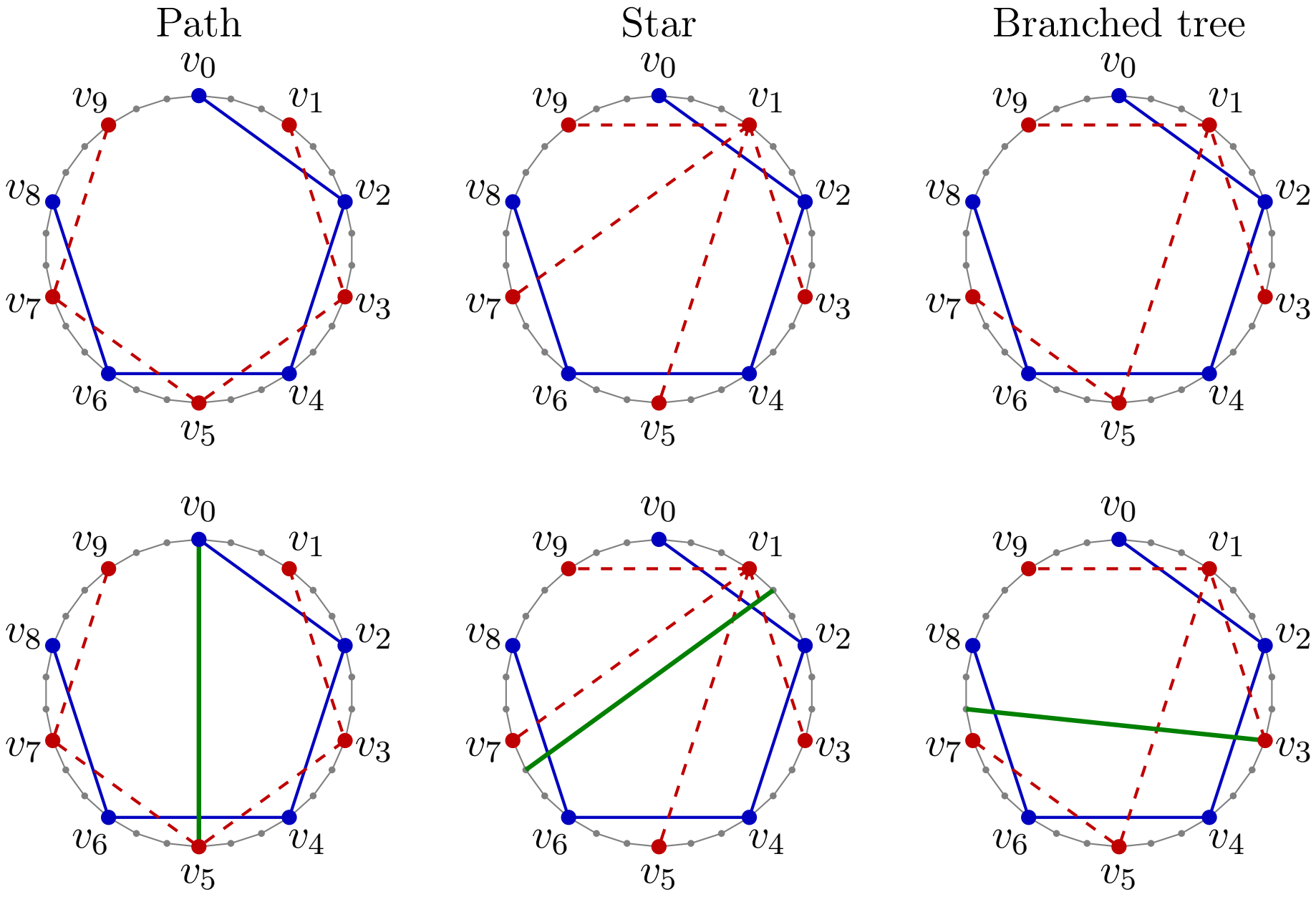

For larger cycles, we follow the same construction, marking ten vertices as equally spaced as possible.
Whether we add eight or nine edges, Theorem~\ref{th:main} guarantees that the resulting graph $G_n$ satisfies
\[
    \lim_{n\to\infty}
    \frac{\lambda_1(G_n)}{\lambda_1(C_n)}=25.
\]
Thus, regardless of the choice of trees and, in the nine-edge case, the placement of the additional edge, we obtain an asymptotically optimal twenty-fivefold increase in algebraic connectivity.
\end{example}

%
%

The construction in Theorem~\ref{th:main} comes from solving a continuum version of the placement problem.
We replace the cycle $C_n$ with a circle of circumference one, whose algebraic connectivity is $4\pi^2$.
In this setting, adding an edge between two points $x$ and $y$ amounts to identifying them as a single vertex.

As in the discrete construction, for $p\geq 2$, we set $k=\lfloor p/2\rfloor+1$ and mark $2k$ equally spaced points around the circle.
We use one spanning tree to identify the even-indexed marks as a single vertex and another to identify the odd-indexed marks as a second vertex.
Regardless of the choice of trees, we obtain the same metric graph, known as a \emph{banana graph}: the $2k$ equal arcs of the circle now join the same two vertices.
We show that its algebraic connectivity is $4\pi^2k^2$, which attains the interlacing bound.
For even $p$, the two trees use all $p$ identifications.
For odd $p$, we may identify any additional pair of points and still attain the bound.

We then use the optimal continuum construction to place edges on $C_n$.
We round the marks to the nearest vertices and add the edges of the two trees, together with one additional edge if $p$ is odd.
For each fixed $p$, we show that the resulting algebraic connectivity lies within $O(n^{-3})$ of the interlacing bound.

Unlike in the continuum, the choice of trees matters on the finite cycle.
When $p$ is even and $2k$ divides $n$, we quantify this dependence by computing the leading term in the gap to the interlacing bound:
\[
    \lambda_{p+1}(C_n)-\lambda_1(G_n)
    =\frac{C(T_1,T_2)}{n^3}+O(n^{-4}),
\]
where $C(T_1,T_2)$ is a constant that depends only on the two trees $T_1$ and $T_2$.

We also compare different placements numerically and conclude with exact optimality results for two and three added edges.

\section{Point identifications on the unit circle}
We view the circle $\mathbb T$ of circumference one as a metric graph consisting of a single vertex and a loop of length one.
The loop is represented by the interval $[0,1]$, with both endpoints identified with the same vertex. 
We use the standard metric graph Laplacian \cite[Sec.~2]{surgery}, which on the circle is the periodic Laplacian on $L^2(0,1)$.

The periodic Laplacian $L_{\mathbb T}$ is defined by
\[
\begin{aligned}
    &L_{\mathbb T}u=-u'',\\
    &\operatorname{dom}(L_{\mathbb T})
    =H^2(\mathbb T)
        =\{u\in H^2(0,1):u(0)=u(1),\quad u'(0)=u'(1)\},
\end{aligned}
\]
where $H^2(0,1)$ is the space of square-integrable functions with square-integrable first and second weak derivatives.

Solving $-u''=\lambda u$ with periodic boundary conditions, we obtain the eigenvalue $0$ with eigenfunction $1$ and, for each integer $r\geq 1$, the eigenvalue $(2\pi r)^2$ with eigenfunctions
\[
    \cos(2\pi r x)
    \qquad\text{and}\qquad
    \sin(2\pi r x).
\]
These functions form a complete orthogonal basis of $L^2(0,1)$.
Thus the eigenvalue zero is simple and every positive eigenvalue has multiplicity two.
Listing the eigenvalues in nondecreasing order and counting multiplicity, we obtain
\begin{equation}\label{eq:circle}
    \lambda_0(\mathbb T)=0,\qquad
    \lambda_{2r-1}(\mathbb T)=\lambda_{2r}(\mathbb T)
    =4\pi^2r^2,\qquad r\geq1.
\end{equation}
In particular, the algebraic connectivity of the circle is $\lambda_1(\mathbb T)=4\pi^2$.

The analogue of the graph energy $x^\top L_Gx$ on the circle is the quadratic form associated with $L_{\mathbb T}$ \cite[Sec.~2]{surgery}, given by
\[
\begin{aligned}
    &q(u)=\int_0^1 |u'(x)|^2\,dx,\\
    &\operatorname{dom}(q)=H^1(\mathbb T)
    =\{u\in H^1(0,1):u(0)=u(1)\},
\end{aligned}
\]
where $H^1(0,1)$ is the space of square-integrable functions with square-integrable first weak derivatives.
Every function in $H^1(0,1)$ has a unique continuous representative on $[0,1]$, so pointwise values are well-defined.
This allows us to represent the identification of two points $a$ and $b$ on the circle by imposing the linear constraint $u(a)=u(b)$.

We now use point identifications to model the addition of edges in the continuum.
Let
\[
    F=\{(a_1,b_1),\ldots,(a_p,b_p)\}
\]
be a family of $p$ pairs of points on $\mathbb T$.
For each pair, we identify the two points as a single vertex.
We denote the resulting metric graph by $\Gamma_F$.

The endpoints of the pairs in $F$ divide the circle into arcs.
Each arc becomes an edge of $\Gamma_F$ and retains its original length.
Its endpoints are the vertices corresponding to the two ends of the arc.
If both endpoints become the same vertex, the edge is a loop.

\begin{figure}[htbp]
\centering
\begin{tikzpicture}[
    graph edge/.style={draw=black!75, thick},
    mark A/.style={circle, fill=blue!70!black, inner sep=2.1pt},
    mark B/.style={rectangle, fill=red!70!black, inner sep=1.9pt},
    arc label/.style={font=\small, fill=white, inner sep=1.3pt}
]
    \draw[graph edge] (0,0) circle[radius=1.55];
    \foreach \letter/\ang/\markstyle in
        {a/110/mark A,d/40/mark B,b/-35/mark A,
         c/-80/mark A,e/-175/mark B} {
        \node[\markstyle] at (\ang:1.55) {};
        \node at (\ang:1.82) {$\letter$};
    }
    \foreach \idx/\ang in {1/75,2/2.5,3/-57.5,4/-127.5,5/147.5} {
        \node[arc label] at (\ang:1.28) {$I_{\idx}$};
    }

    \draw[->, thick] (2.05,0) -- (3.35,0);

    \begin{scope}[xshift=4.9cm]
        \coordinate (A) at (0,0);
        \coordinate (B) at (3,0);

        \foreach \idx/\bendheight in {1/1.65,2/0.58,4/-0.58,5/-1.65} {
            \draw[graph edge]
                (A) .. controls (0.85,\bendheight)
                            and (2.15,\bendheight) ..
                node[midway,arc label] {$I_{\idx}$} (B);
        }

        \draw[graph edge]
            (A) .. controls (-1.38,1.30) and (-1.38,-1.30) ..
            node[midway,arc label] {$I_3$} (A);

        \node[mark A] at (A) {};
        \node[mark B] at (B) {};
        \node[above=4pt] at (A) {$A$};
        \node[right=4pt] at (B) {$B$};
    \end{scope}
\end{tikzpicture}
\caption{The round marks on the circle form vertex $A$, and the square marks form vertex $B$. Each label $I_j$ follows the same arc from the circle to the resulting metric graph.}
\label{fig:point-identification}
\end{figure}
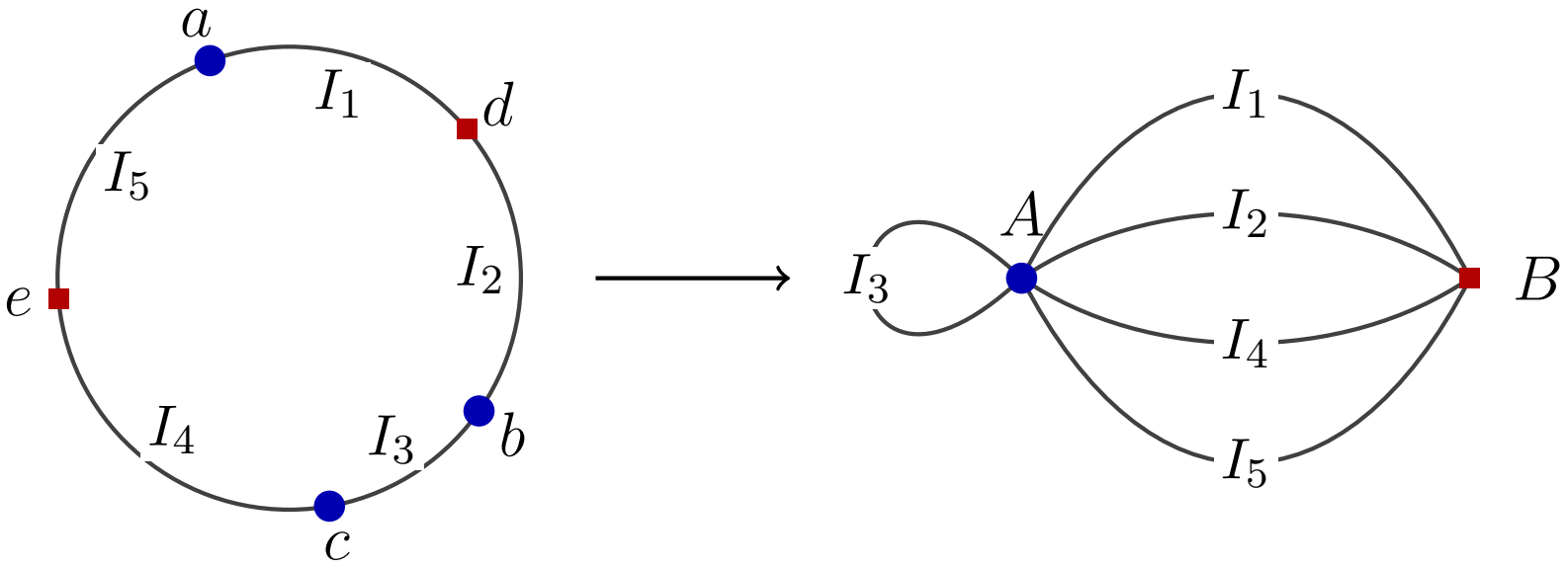

Figure~\ref{fig:point-identification} illustrates this construction for
$F=\{(a,b),(b,c),(d,e)\}$.
The points $a$, $b$, and $c$ become a single vertex $A$, while $d$ and $e$ become a second vertex $B$.
The arc $I_3$ becomes a loop at $A$, and the other four arcs become parallel edges joining $A$ and $B$.

We use the standard Kirchhoff Laplacian $L_F$ on $\Gamma_F$ \cite[Sec.~2]{surgery}.
It acts as the negative second derivative along each edge.
At each vertex, functions in its domain are continuous and the sum of their derivatives directed away from the vertex is zero, counting both ends of a loop.

Since the edges of $\Gamma_F$ are the original arcs of the circle, point identifications do not change the expression for the quadratic form.
They only restrict its domain: a function must take the same value at any two points that we identify.
Thus the quadratic form associated with $L_F$ is
\[
\begin{aligned}
    &q_F(u)=\int_0^1 |u'(x)|^2\,dx,\\
    &\operatorname{dom}(q_F)=V_F
    :=\{u\in H^1(\mathbb T):
        u(a_j)=u(b_j),\quad j=1,\ldots,p\}.
\end{aligned}
\]
Each pair imposes one linear constraint, so
\[
    \operatorname{codim}_{H^1(\mathbb T)}V_F\leq p.
\]

Let $\lambda_j(F)$ denote the eigenvalues of $L_F$, listed in nondecreasing order and counting multiplicity.
Since $\Gamma_F$ is connected, the eigenvalue $\lambda_0(F)=0$ is simple, with constant eigenfunctions.
By the Rayleigh principle \cite[Eq.~(2.7)]{surgery}, the algebraic connectivity of $\Gamma_F$ is
\begin{equation}\label{eq:form}
    \lambda_1(F)
    =\min_{\substack{0\ne u\in V_F\\
                    \int_0^1 u(x)\,dx=0}}
    \frac{\displaystyle\int_0^1 |u'(x)|^2\,dx}
         {\displaystyle\int_0^1 |u(x)|^2\,dx}.
\end{equation}

We can now obtain an interlacing inequality analogous to \eqref{eq:bound} for the discrete cycle.

\begin{lemma}\label{lem:inter}
Let $F$ be a family of $p$ pairs of points on the circle $\mathbb T$ of circumference one.
Then
\begin{equation}\label{eq:circle-interlacing}
    \lambda_j(\mathbb T)
    \leq \lambda_j(F)
    \leq \lambda_{j+p}(\mathbb T),
    \qquad j\geq0.
\end{equation}
In particular, setting $k=\lfloor p/2\rfloor+1$, we have
\[
    \lambda_1(F)\leq\lambda_{p+1}(\mathbb T)
    =4\pi^2k^2.
\]
\end{lemma}

\begin{proof}
The first inequality in \eqref{eq:circle-interlacing} follows from the min-max principle, since $V_F\subseteq H^1(\mathbb T)$ and the quadratic form is unchanged.

To prove the second inequality, let $W$ be the space spanned by the first $j+p+1$ orthonormal eigenfunctions of $L_{\mathbb T}$.
Since $V_F$ has codimension at most $p$ in $H^1(\mathbb T)$,
\[
    \dim(W\cap V_F)\geq j+1.
\]
Moreover, for every nonzero $u\in W\cap V_F$,
\[
    \frac{q_F(u)}{\|u\|_{L^2(0,1)}^2}
    =\frac{q(u)}{\|u\|_{L^2(0,1)}^2}
    \leq\lambda_{j+p}(\mathbb T).
\]
The min-max principle therefore gives
$\lambda_j(F)\leq\lambda_{j+p}(\mathbb T)$.

Taking $j=1$ and using \eqref{eq:circle}, we obtain
\[
    \lambda_1(F)\leq\lambda_{p+1}(\mathbb T)
    =4\pi^2k^2,
\]
since $p+1$ is either $2k-1$ or $2k$.
\end{proof}

The interlacing inequality is also a consequence of the vertex-gluing results in \cite[Theorem~5.3]{BerkolaikoKuchment2012} and \cite[Theorem~3.4(1)]{surgery}.

Our next goal is to choose the $p$ pairs of points so that the algebraic connectivity of $\Gamma_F$ attains this upper bound.

\section{Attaining the interlacing bound on the circle}

Fix $p\geq 2$ and set $k=\lfloor p/2\rfloor+1$.
Our goal is to choose $p$ pairs of points on the circle so that the resulting metric graph has the largest possible algebraic connectivity.
By Lemma~\ref{lem:inter}, this value cannot exceed $4\pi^2k^2$.
We now show how to attain this upper bound.

The idea is to start with an eigenfunction of the circle Laplacian associated with the target eigenvalue $4\pi^2k^2$,
\[
    u(x)=\cos(2\pi kx).
\]
We want to identify points in such a way that $u$ remains an eigenfunction of the resulting metric graph.
For this to happen, the points we identify must have the same function value.

Consider the maxima and minima of $u$, which occur at the $2k$ equally spaced points
\[
    x_j=\frac{j}{2k},\qquad j=0,\ldots,2k-1.
\]
At these points,
\[
    u(x_j)=(-1)^j,\qquad u'(x_j)=0.
\]
Thus we can identify any two maxima or any two minima without violating the continuity or Kirchhoff conditions.
The function $u$ therefore remains an eigenfunction with eigenvalue $4\pi^2k^2$.
This is analogous to Merris's edge principle for finite graphs \cite[Theorem~3.1]{merris}.

Of course, preserving this eigenvalue is not enough.
We must choose the identifications so that the resulting metric graph has no positive eigenvalue below $4\pi^2k^2$.

Our construction is to identify all the maxima as a single vertex $A$ and all the minima as a second vertex $B$.
There are $k$ maxima and $k$ minima, so we can accomplish this with $k-1$ identifications in each group.
To specify these identifications, we choose any spanning tree on the even-indexed points and any spanning tree on the odd-indexed points.
Each tree edge specifies a pair of points to identify.
In total, we use $2k-2$ identifications.

What does the resulting metric graph look like?
Since the maxima and minima alternate around the circle, each arc between consecutive marks joins $A$ to $B$.
There are $2k$ such arcs, each of length $1/(2k)$.
Thus, regardless of the choice of trees, we obtain the same metric graph with two vertices joined by $2k$ edges of equal length.
This is known as an equilateral \emph{banana graph}, also called a \emph{pumpkin} or \emph{mandarin graph} in the literature \cite{BandLevy2017,BKKM2017}.
As we show below, its first positive eigenvalue is precisely $4\pi^2k^2$.

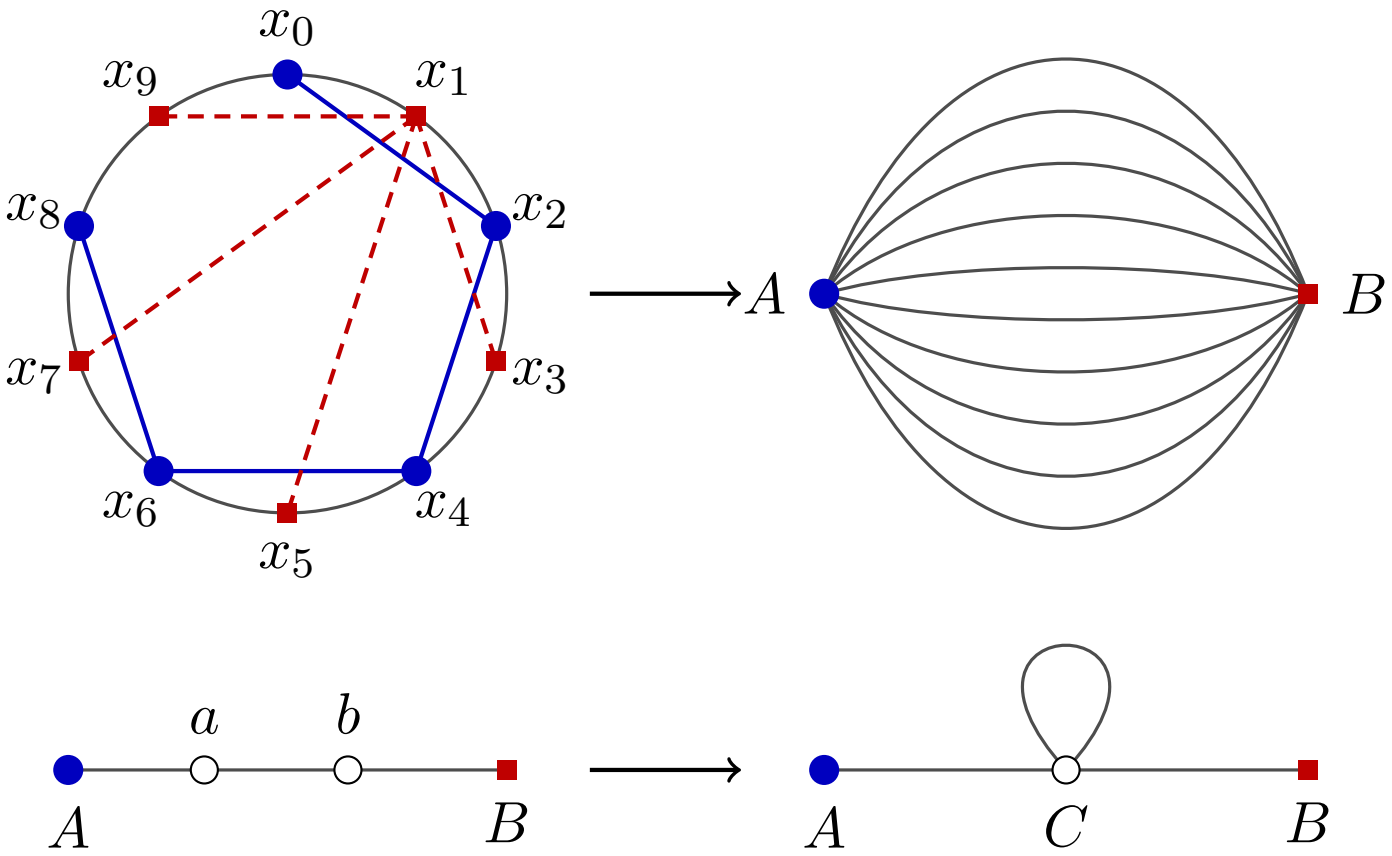
\begin{figure}[htbp]
\centering
\begin{tikzpicture}[
    even tree/.style={blue!75!black, thick},
    odd tree/.style={red!75!black, thick, densely dashed},
    graph edge/.style={black!70, semithick},
    even mark/.style={circle, fill=blue!75!black, inner sep=2pt},
    odd mark/.style={rectangle, fill=red!75!black, inner sep=1.8pt},
    extra mark/.style={circle, draw=black, fill=white, inner sep=1.8pt},
    every node/.style={font=\small}
]
    \draw[graph edge] (0,0) circle[radius=1.45];
    \foreach \j in {0,...,9} {
        \coordinate (x\j) at ({90-36*\j}:1.45);
    }
    \draw[even tree] (x0) -- (x2) -- (x4) -- (x6) -- (x8);
    \foreach \j in {3,5,7,9} {
        \draw[odd tree] (x1) -- (x\j);
    }
    \foreach \j in {0,2,4,6,8} {
        \node[even mark] at (x\j) {};
    }
    \foreach \j in {1,3,5,7,9} {
        \node[odd mark] at (x\j) {};
    }
    \foreach \j in {0,...,9} {
        \node at ({90-36*\j}:1.76) {$x_{\j}$};
    }

    \draw[->,thick] (2.00,0) -- (3.00,0);
    \coordinate (A) at (3.55,0);
    \coordinate (B) at (6.75,0);
    \foreach \bendheight in {-2.07,-1.61,-1.15,-0.69,-0.23,
                              0.23, 0.69, 1.15, 1.61, 2.07} {
        \draw[graph edge] (A)
            .. controls (4.35,\bendheight) and (5.95,\bendheight) ..
            (B);
    }
    \node[even mark,label=left:$A$] at (A) {};
    \node[odd mark,label=right:$B$] at (B) {};

    \begin{scope}[yshift=-3.15cm]
        \draw[graph edge] (-1.45,0) -- (1.45,0);
        \node[even mark,label=below:$A$] at (-1.45,0) {};
        \node[odd mark,label=below:$B$] at (1.45,0) {};
        \node[extra mark,label=above:$a$] at (-0.55,0) {};
        \node[extra mark,label=above:$b$] at (0.40,0) {};

        \draw[->,thick] (2.00,0) -- (3.00,0);

        \coordinate (C) at (5.15,0);
        \draw[graph edge] (3.55,0) -- (C) -- (6.75,0);
        \draw[graph edge] (C)
            .. controls (4.15,1.10) and (6.15,1.10) .. (C);
        \node[even mark,label=below:$A$] at (3.55,0) {};
        \node[odd mark,label=below:$B$] at (6.75,0) {};
        \node[extra mark,label=below:$C$] at (C) {};
    \end{scope}
\end{tikzpicture}
\caption{Top: for $p=8$, the two trees identify the ten marks as
vertices $A$ and $B$. Each circle arc becomes an edge of length
$1/10$. Bottom: one possible ninth identification, shown only on
the affected edge. Identifying $a$ and $b$ creates the vertex $C$.
The segment between them becomes a loop at $C$.}
\label{fig:circle-banana}
\end{figure}

For even $p=2k-2$, the construction uses all $p$ identifications and attains the interlacing bound.
For odd $p=2k-1$, we have one identification left.
Since an additional identification cannot decrease the algebraic connectivity and the interlacing bound is the same for $2k-2$ and $2k-1$ identifications, we may identify any additional pair of distinct points on the circle and still attain the bound.
Figure~\ref{fig:circle-banana} illustrates both cases.

\begin{theorem}\label{th:cont}
Fix $p\geq2$ and set $k=\lfloor p/2\rfloor+1$.
Among all families of $p$ point identifications on the circle of circumference one,
\[
    \max_{|F|=p}\lambda_1(F)=4\pi^2k^2.
\]
To attain this maximum, mark the $2k$ equally spaced points
\[
    x_j=\frac{j}{2k},\qquad j=0,\ldots,2k-1.
\]
Choose any spanning tree on the even-indexed points and any spanning tree on the odd-indexed points, and identify the endpoints of each tree edge.
For even $p$, this completes the construction.
For odd $p$, identify any additional pair of distinct points on the circle.
\end{theorem}
\begin{proof}
Let $F_0$ consist of the $2k-2$ pairs specified by the trees.
The graph $\Gamma_{F_0}$ is an equilateral banana graph with $2k$ edges of length $\ell=1/(2k)$. 
Its first positive eigenvalue is $(\pi/\ell)^2$ \cite[Eq.~(3.4)]{pumpkin}. 
Hence
\[
    \lambda_1(F_0)=4\pi^2k^2.
\]
This attains the bound in Lemma~\ref{lem:inter} for $p=2k-2$.

For $p=2k-1$, let $F$ consist of $F_0$ and one additional pair.
Since $V_F\subseteq V_{F_0}$, the Rayleigh principle gives
$\lambda_1(F_0)\leq\lambda_1(F)$. Lemma~\ref{lem:inter} gives
the same upper bound for $2k-1$ pairs as for $2k-2$. Therefore
\[
    4\pi^2k^2=\lambda_1(F_0)
    \leq\lambda_1(F)\leq4\pi^2k^2.
\]
\end{proof}

%
\section{Asymptotic optimality on the finite cycle}

In the previous section, we showed how to attain the interlacing bound on the circle through point identifications.
We now show that the same construction, when applied to the finite cycle $C_n$, asymptotically attains the discrete interlacing bound.
Although the relationship between the spectra of discrete and metric graphs has been studied in other settings \cite{Faber2006,BerkolaikoLatushkinSukhtaiev2019}, we work directly with the Laplacian matrix of the augmented cycle.
This allows us to quantify how close our construction comes to the interlacing bound and how the choice of trees affects this gap.

Fix $p\geq2$ and set $k=\lfloor p/2\rfloor+1$.
We begin with the case where $2k$ divides $n$, so that we can mark $2k$ equally spaced vertices on the cycle.
For even $p$, we determine the leading term in the gap to the interlacing bound and show how it depends on the choice of the two trees.
We then extend our analysis to the case where $2k$ does not divide $n$ by rounding each mark to the nearest vertex.
In both cases, we show that the resulting algebraic connectivity lies within $O(n^{-3})$ of the interlacing bound.

\subsection{Equally spaced vertices}

Fix $k\geq 2$ and suppose that $n=2km$. 
Write $N=2k$. 
We can now place the $N$ marks exactly as on the circle by choosing the vertices
\[
    v_j=jm,\qquad 0\leq j<N.
\]
Consecutive marks are $m$ cycle edges apart. 
We first consider $p=2k-2$ added edges. 
Choose a spanning tree on the even-indexed marks and another on the odd-indexed marks. 
Let $H$ be the union of the two trees. We write $G_n=C_n+H$ for the graph obtained by adding the edges of $H$ to $C_n$.

Every choice of trees produces the same metric graph on the circle.
On the finite cycle, the choice affects how closely the algebraic connectivity approaches the interlacing bound. 
To quantify this dependence, we use two $N\times N$ matrices indexed by the marked vertices $v_0,\ldots,v_{N-1}$. 
The matrix $A$ records their order around the cycle: $A_{ij}=1$ if $v_i$ and $v_j$ are consecutive marks, and $A_{ij}=0$ otherwise. 
We count $v_{N-1}$ and $v_0$ as consecutive. 
The second matrix, $L_H$, is the Laplacian of the two trees on these same vertices.

Set
\[
    Q=2I+A,\qquad
    K=\ker L_H=\operatorname{span}\{\mathbf 1,\sigma\},
    \qquad \sigma_j=(-1)^j.
\]
The description of $K$ follows because $H$ has two connected
components, one on each parity class. 
Define
\begin{equation}\label{eq:rho}
    \rho_H
    =\max_{0\ne z\in K^\perp}
      \frac{z^\top Qz}{z^\top L_Hz}.
\end{equation}
Both quadratic forms are positive definite on $K^\perp$. 
Indeed,
\[
    z^\top Qz=\sum_{j=0}^{N-1}(z_j+z_{j+1})^2,
    \qquad z_N=z_0,
\]
so $\ker Q=\operatorname{span}\{\sigma\}$. 
Thus $\rho_H$ is the largest generalized eigenvalue of the pair $(Q,L_H)$ on a space of dimension $2k-2$.

\begin{theorem}\label{th:aligned}
Fix $k\geq2$ and a choice of trees $H$. 
As $n=2km\to\infty$,
\[
    \lambda_{2k-1}(C_n)-\lambda_1(G_n)
    =\frac{16\pi^2k^3\rho_H}{n^3}+O_{k,H}(n^{-4}).
\]
\end{theorem}

Here $\lambda_{2k-1}(C_n)=4\sin^2(\pi k/n)$ is the interlacing bound for $2k-2$ added edges. 
The theorem identifies the first term in the gap to this bound. 
To prove the theorem, we first show how the values of an eigenvector at the marks determine its values along the paths between them.
We then obtain an equation involving only the $N$ marked values.
The lemma applies whenever all new edges join marked vertices.

\begin{lemma}\label{lem:reduce}
Let $H'$ be a graph of new edges between the $N$ marked vertices,
and assume $m\geq2$. For $0<\theta<\pi/m$, the number
$\lambda=2-2\cos\theta$ is an eigenvalue of the augmented cycle
if and only if the matrix
\begin{equation}\label{eq:M}
    M(\theta)
    =2\cos(m\theta)I-A
     +\frac{\sin(m\theta)}{\sin\theta}\,L_{H'}
\end{equation}
is singular.
\end{lemma}

\begin{proof}
Let $y_j$ be the value of an eigenvector at $v_j$. On the arc from
$v_j$ to $v_{j+1}$, write $x_s$ for its value $s$ steps from $v_j$.
At the interior vertices, the eigenvalue equation is
\[
    x_{s+1}-2\cos\theta\,x_s+x_{s-1}=0,
    \qquad 1\leq s<m.
\]
Since $\sin(m\theta)\ne0$, the endpoint values determine the solution
uniquely:
\[
    x_s=
    \frac{\sin((m-s)\theta)y_j+\sin(s\theta)y_{j+1}}
         {\sin(m\theta)},
    \qquad 0\leq s\leq m.
\]
At $v_j$, the two neighboring values on the cycle sum to
\[
    \frac{2\sin((m-1)\theta)y_j
           +\sin\theta\,(y_{j-1}+y_{j+1})}{\sin(m\theta)}.
\]
Substituting this sum into the eigenvalue equation at $v_j$ and
using $(Ay)_j=y_{j-1}+y_{j+1}$ yields $(M(\theta)y)_j=0$.

Conversely, every nonzero vector in $\ker M(\theta)$ extends by the
same interpolation formula to an eigenvector on the full graph.
Uniqueness on each arc also shows that an eigenvector cannot vanish
at every mark.
\end{proof}

We now use the lemma to locate the first positive eigenvalue and
estimate its distance from the interlacing bound.

\begin{proof}[Proof of Theorem~\ref{th:aligned}]
Apply Lemma~\ref{lem:reduce} with $H'=H$. Since
$A\mathbf 1=2\mathbf 1$ and $A\sigma=-2\sigma$, both $A$ and $L_H$
leave $K$ and $K^\perp$ invariant. On $K$, the two eigenvalues of
$M(\theta)$ are $2\cos(m\theta)-2$ and $2\cos(m\theta)+2$.
Neither vanishes for $0<\theta<\pi/m$. It therefore suffices to
find the first value of $\theta$ at which the restriction to
$K^\perp$ is singular.

Set
\[
    r(\theta)=\frac{\sin(m\theta)}{\sin\theta},
    \qquad
    \alpha(\theta)=2\bigl(1+\cos(m\theta)\bigr).
\]
Then $M(\theta)=r(\theta)L_H-Q+\alpha(\theta)I$. For $\alpha\geq0$,
define
\[
    \rho(\alpha)
    =\max_{\substack{z\in K^\perp\\z^\top L_Hz=1}}
       \bigl(z^\top Qz-\alpha\|z\|^2\bigr).
\]
In particular, $\rho(0)=\rho_H$. On $K^\perp$, the matrix
$M(\theta)$ is positive definite when
$r(\theta)>\rho(\alpha(\theta))$. At equality, it is positive
semidefinite and singular. The function $\rho$ is nonincreasing
and Lipschitz: the maximum is over a compact ellipsoid, on which
the slopes $-\|z\|^2$ are bounded.

As $\theta$ increases from $0$ to $\pi/m$, $r(\theta)$ decreases
strictly from $m$ to zero. Indeed,
\[
    \frac{r'(\theta)}{r(\theta)}
      =m\cot(m\theta)-\cot\theta<0,
\]
because $x\cot x$ decreases on $(0,\pi)$. Over the same interval,
$\alpha(\theta)$ decreases from $4$ to zero. Hence
$\rho(\alpha(\theta))$ is nondecreasing, with endpoint limits
$\rho(4)\leq0$ and $\rho_H>0$. The first inequality follows from
$Q\preceq4I$. Consequently, there is a unique $\theta_m$ satisfying
\[
    r(\theta_m)=\rho(\alpha(\theta_m)).
\]
This is the first singularity of $M(\theta)$. Since $2-2\cos\theta$
increases on this interval, Lemma~\ref{lem:reduce} yields
$\lambda_1(G_{n})=2-2\cos\theta_m$.

It remains to estimate $\theta_m$. Put $t_m=m\theta_m$. The root
equation gives
\[
    \frac{\sin t_m}{\sin(t_m/m)}\leq\rho_H.
\]
Since $\sin(t_m/m)\leq t_m/m$, we have
$\sin t_m/t_m\leq\rho_H/m$. Thus $t_m\to\pi$. Moreover,
$\sin t_m\leq\pi\rho_H/m$, so $\pi-t_m=O(m^{-1})$.
Write $t_m=\pi-s_m/m$, where $s_m=O(1)$. Taylor expansion gives
\[
    r(\theta_m)=\frac{s_m}{\pi}+O(m^{-1}),
    \qquad
    \alpha(\theta_m)=O(m^{-2}).
\]
By the Lipschitz bound,
$\rho(\alpha(\theta_m))=\rho_H+O(m^{-2})$. Substituting into the
root equation gives $s_m=\pi\rho_H+O(m^{-1})$, and hence
\[
    \theta_m=\frac{\pi}{m}-\frac{\pi\rho_H}{m^2}+O(m^{-3}).
\]
Finally, the interlacing bound is
$\lambda_{2k-1}(C_n)=2-2\cos(\pi/m)$. Therefore
\[
    \lambda_{2k-1}(C_n)-\lambda_1(G_{n})
    =2\bigl(\cos\theta_m-\cos(\pi/m)\bigr)
    =\frac{2\pi^2\rho_H}{m^3}+O(m^{-4}).
\]
Substituting $m=n/(2k)$ proves the theorem.
\end{proof}

For odd $p=2k-1$, add any new edge $e$ to $G_{n}$. Its endpoints
may be marked or unmarked. Adding $e$ can only increase the algebraic
connectivity, and the interlacing bound is unchanged because
$\lambda_{2k}(C_n)=\lambda_{2k-1}(C_n)$. Thus
\[
    0\leq \lambda_{2k}(C_n)-\lambda_1(G_{n}+e)
    \leq \lambda_{2k-1}(C_n)-\lambda_1(G_{n}).
\]
Theorem~\ref{th:aligned} therefore bounds the gap for every choice
of the additional edge.

Theorem~\ref{th:aligned} shows that the choice of trees affects how quickly the algebraic connectivity approaches the interlacing bound. 
We now relate $\rho_H$ to the algebraic connectivity of the two trees.

\begin{proposition}\label{prop:rho-bounds}
Let $T_1$ and $T_2$ be the two trees in our construction, and
let $H=T_1\cup T_2$. Then
\[
    \frac{2}{\min\{\lambda_1(T_1),\lambda_1(T_2)\}}
    \leq \rho_H \leq
    \frac{4}{\min\{\lambda_1(T_1),\lambda_1(T_2)\}}.
\]
\end{proposition}

\begin{proof}
Set
\[
    \gamma=\min\{\lambda_1(T_1),\lambda_1(T_2)\}.
\]
Since $K=\ker L_H$, the smallest eigenvalue of $L_H$ on $K^\perp$ is $\gamma$. 
Thus, for every $z\in K^\perp$, $z^\top L_H z\geq\gamma\|z\|^2$.
Moreover, $Q=2I+A\preceq4I$, so $z^\top Qz\leq4\|z\|^2$.
Combining these inequalities gives
\[
    \rho_H
    =\max_{0\neq z\in K^\perp}
    \frac{z^\top Qz}{z^\top L_Hz}
    \leq\frac{4}{\gamma}.
\]

To prove the lower bound, assume without loss of generality that $\gamma=\lambda_1(T_1)$.
Let $z$ be a Fiedler vector of $T_1$ extended by zeros to the vertices of $T_2$.
Then $z\in K^\perp$ and $z^\top L_Hz=\gamma\|z\|^2$.
Since consecutive marks belong to different trees, we have $z^\top Az=0$. Hence $z^\top Qz=2\|z\|^2$, and therefore
\[
    \rho_H\geq
    \frac{z^\top Qz}{z^\top L_Hz}
    =\frac{2}{\gamma}.
\]
\end{proof}

Among all trees on $k\geq3$ vertices, the path $P_k$ has the smallest algebraic connectivity, while the star $S_k$ has the largest \cite{Fiedler1973}.
Thus, for every tree $T$ on $k$ vertices,
\[
    4\sin^2\left(\frac{\pi}{2k}\right)
    =\lambda_1(P_k)
    \leq\lambda_1(T)
    \leq\lambda_1(S_k)=1.
\]
Combining these inequalities with Proposition~\ref{prop:rho-bounds} gives
\[
    2\leq\rho_H\leq
    \frac{1}{\sin^2(\pi/(2k))}.
\]
The proposition suggests choosing trees with large algebraic
connectivity.
In particular, two stars minimize the upper bound on $\rho_H$, while any pair containing a path maximizes both the lower and upper bounds.

%
%
%
%
%

\subsection{Rounding to the nearest vertices}

When $N=2k$ does not divide $n$, we cannot place the $N$ marks at equal intervals on $C_n$. 
Instead, we round each ideal position $jn/N$ to the nearest vertex, rounding up in case of a tie:
\[
    v_j=\left\lfloor \frac{jn}{N}+\frac12\right\rfloor,
    \qquad 0\leq j<N.
\]
Set $v_N=n$ to count the edges on the final arc back to $v_0=0$.
The number of cycle edges between consecutive marks satisfies
\[
    v_{j+1}-v_j\in
    \left\{\left\lfloor\frac nN\right\rfloor,
           \left\lceil\frac nN\right\rceil\right\},
    \qquad 0\leq j<N.
\]
Thus the arc lengths differ by at most one edge. 
For $n\geq N$, each arc contains at least one edge, so the marks are distinct.

We now choose the two trees as before. 
Each tree edge joins marks of the same parity. In either direction around the cycle, we pass a mark of the opposite parity before reaching the other endpoint.
Thus the endpoints are nonadjacent in $C_n$. Since the two trees have disjoint vertex sets, together they add $2k-2$ distinct new
edges.

To compare the rounded construction with the equally spaced one, we subdivide one cycle edge on each shorter arc. 
This makes every arc $\lceil n/N\rceil$ edges long and leaves the two trees in place.
The next lemma shows that this operation can only decrease the algebraic connectivity.
This result also appears in \cite[Lemma~4.6]{LewNevoPeledRaz2025}.
We include a short variational proof.

\begin{lemma}\label{lem:sub}
Let $G$ be a connected unweighted graph, and let $\{u,v\}$ be an edge of $G$. Form $\widetilde G$ by replacing $\{u,v\}$ with the
two edges $\{u,w\}$ and $\{w,v\}$, where $w$ is a new vertex.
Then
\[
    \lambda_1(\widetilde G)\leq \lambda_1(G).
\]
\end{lemma}

\begin{proof}
We use the variational formula
\[
    \lambda_1(G)
    =\min_{x\ \mathrm{nonconstant}}
      \frac{\displaystyle\sum_{\{i,j\}\in E(G)}(x_i-x_j)^2}
           {\displaystyle\min_{c\in\mathbb R}
            \sum_{i\in V(G)}(x_i-c)^2}.
\]
Indeed, the denominator is minimized at the mean of $x$, and
subtracting the mean preserves every difference $x_i-x_j$.

Choose a minimizing vector $x$ and extend it to $\widetilde G$
by setting $x_w=x_u$. The two new edges contribute
\[
    (x_u-x_w)^2+(x_w-x_v)^2=(x_u-x_v)^2,
\]
so the numerator stays the same. For every $c\in\mathbb R$, the
sum in the denominator gains the nonnegative term $(x_w-c)^2$.
Its minimum over $c$ is therefore at least as large as before.
The extended vector is still nonconstant, so its quotient is at
most $\lambda_1(G)$. Minimizing over all nonconstant vectors on
$\widetilde G$ proves the claim.
\end{proof}

\begin{proof}[Proof of Theorem~\ref{th:main}]
Write $N=2k$. We first consider the even case $p=N-2$.
Let $M=\lceil n/N\rceil$. Each arc between consecutive marks has
either $M-1$ or $M$ cycle edges. On each arc of length $M-1$, we
subdivide one cycle edge. The resulting cycle has $n'=NM$ vertices,
with exactly $M$ edges between consecutive marks. The two trees
still join the same marks. Denote this augmented cycle by $G_{n'}$.

By Lemma~\ref{lem:sub}, each subdivision can only decrease the
algebraic connectivity. Hence $\lambda_1(G_n)\geq\lambda_1(G_{n'})$.
Since the marks in $G_{n'}$ are equally spaced,
Theorem~\ref{th:aligned} gives
\[
    \lambda_1(G_{n'})
    =\frac{N^2\pi^2}{(n')^2}+O_{k,H}\bigl((n')^{-3}\bigr).
\]
We added fewer than $N$ vertices, so
$(n')^{-2}=n^{-2}+O_k(n^{-3})$. For fixed $k$, there are only
finitely many pairs of trees on the $N$ labeled marks. We may
therefore choose a constant $C_k$ such that, for every pair and
all sufficiently large $n$,
\[
    \lambda_1(G_n)\geq \frac{N^2\pi^2}{n^2}-\frac{C_k}{n^3}.
\]
For odd $p=N-1$, we add one further edge. This can only increase
the algebraic connectivity, so the same lower bound holds.

For both values of $p$, the interlacing bound is
\[
    \lambda_{p+1}(C_n)
    =4\sin^2(\pi k/n)
    =\frac{N^2\pi^2}{n^2}+O_k(n^{-4}).
\]
Since $\lambda_1(G_n)\leq a_p(n)\leq\lambda_{p+1}(C_n)$, we obtain
\[
    0\leq \lambda_{p+1}(C_n)-a_p(n)
    \leq \lambda_{p+1}(C_n)-\lambda_1(G_n)
    \leq \frac{C_p}{n^3}
\]
for all sufficiently large $n$. Finally,
$n^2\lambda_{p+1}(C_n)\to N^2\pi^2=4\pi^2k^2$, so
\[
    \lim_{n\to\infty}n^2a_p(n)=4\pi^2k^2,
    \qquad
    \lim_{n\to\infty}\frac{a_p(n)}{\lambda_{p+1}(C_n)}=1.
\]
\end{proof}

\section{Numerical experiments}

We present two numerical experiments to illustrate the performance of our constructions.
In the first experiment, we fix the number of added edges $p$ and increase the number of vertices $n$.
Our theoretical results describe the behavior in this regime: all two-tree constructions approach the interlacing bound, but the choice of trees affects how quickly they approach it.
We also compare these constructions with equally spaced diameters.

In the second experiment, we fix $n$ and increase $p$.
We compare the two-star construction with the greedy algorithm of Ghosh and Boyd.
This experiment shows that the greedy algorithm can give an algebraic connectivity substantially smaller than the optimal value.


\subsection{Comparison of four edges placements}

We first compare four placements of $p=8$ new edges.
We take $n=80,160,\ldots,2000$, so we can place both ten equally spaced marks and eight equally spaced diameters on the cycle.

For the first three placements, we mark ten equally spaced vertices $v_0,\ldots,v_9$ and choose a spanning tree on each parity class. 
We consider two stars, a star and a path, and two paths. In the first placement, we center the stars at $v_0$ and $v_3$. 
In the second placement, we center the star at $v_0$. 
In the fourth placement, we add eight equally spaced diameters.

\begin{figure}[htbp]
    \centering
    \includegraphics[width=\textwidth]{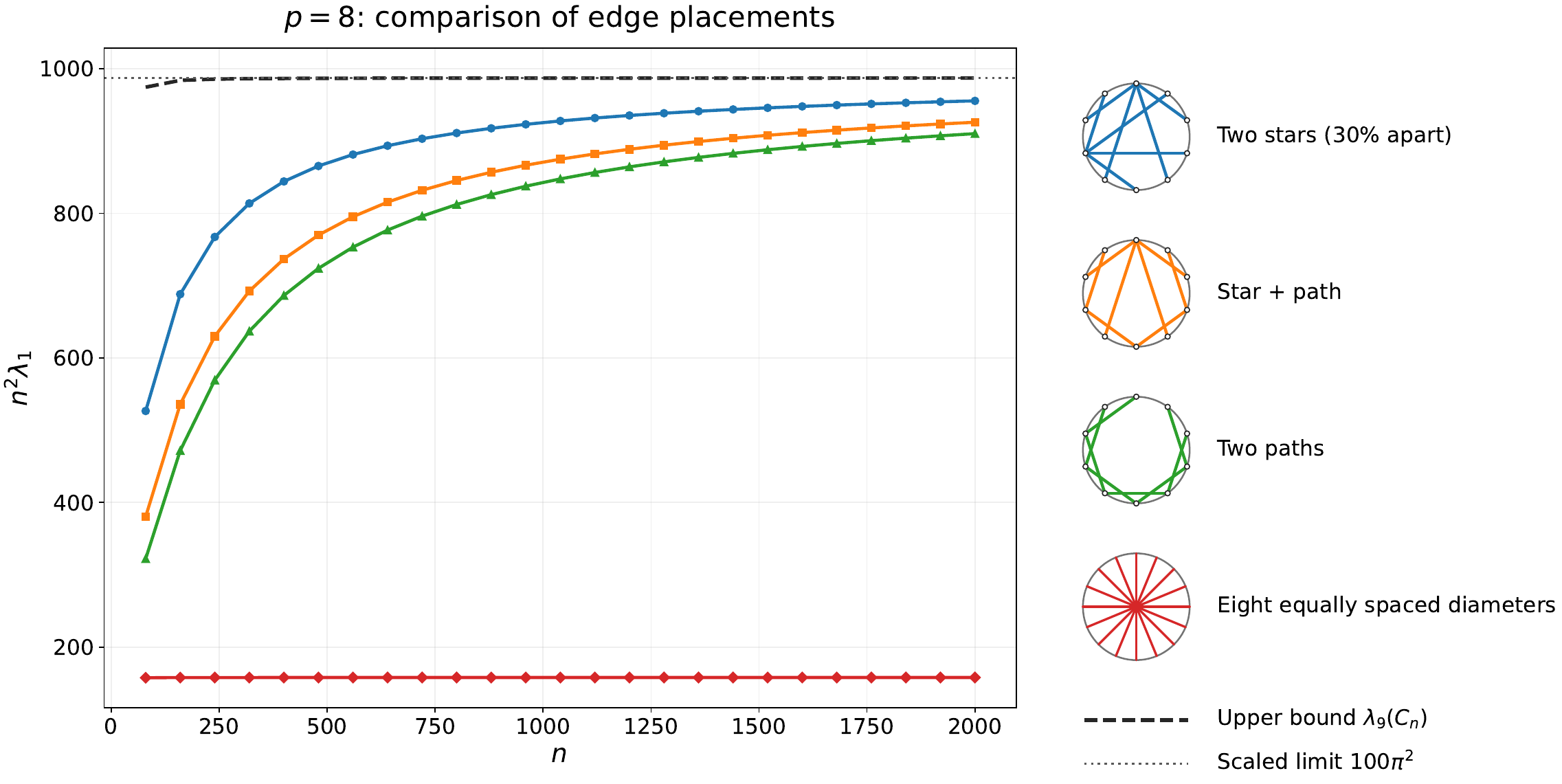}
    \caption{Scaled algebraic connectivity for four placements of eight new edges. 
    The dashed line shows the scaled interlacing bound, and the dotted line shows its limit.}
    \label{fig:p8_comparison}
\end{figure}

For each placement, we form the Laplacian matrix and compute its smallest positive eigenvalue.
Figure~\ref{fig:p8_comparison} shows the scaled algebraic connectivity $n^2\lambda_1(G_n)$ as a function of $n$.
We also plot the scaled interlacing bound
\[
    n^2\lambda_9(C_n)
    =4n^2\sin^2(5\pi/n)
\]
and its limit $100\pi^2$.

All three two-tree placements approach the interlacing bound, but they do so at different rates. 
The two stars give the largest algebraic connectivity among the four placements, followed by the star and the path, and then the two paths.
This difference reflects the dependence of the leading $n^{-3}$ correction on the choice of trees.

In contrast, the equally spaced diameters give a much smaller algebraic connectivity. 
As explained in the introduction, adding diameters preserves a cycle eigenvalue and therefore
\[
    n^2\lambda_1(G_n)
    \leq 4n^2\sin^2(2\pi/n)
    \longrightarrow 16\pi^2.
\]
Thus, although diameters connect vertices that are as far apart as possible on the cycle, they are far from asymptotically optimal.

\subsection{Comparison with a greedy algorithm}

We now fix the number of vertices at $n=2000$ and vary the number of added edges from $p=0$ to $p=50$.
We compare our two-star construction with the greedy algorithm of Ghosh and Boyd \cite{ghoshboyd}.
For odd $p\geq3$, we add the edge $\{v_0,v_1\}$.

The greedy algorithm adds one edge at a time.
Let $G$ be the current graph and let $\mathbf{f}$ be a unit Fiedler vector, that is, an eigenvector of $L_G$ associated with $\lambda_1(G)$.
The algorithm selects an edge $\{i,j\}$ that maximizes
\[
    (f_i-f_j)^2
\]
over all pairs of nonadjacent vertices.
After adding the edge, the algorithm recomputes a Fiedler vector of the new graph.
It repeats this process until it has added $p$ edges.

Note that the greedy algorithm retains all previously added edges as $p$ increases.
In contrast, our construction selects a new set of edges for each value of $p$.

\begin{figure}[htbp]
    \centering
    \includegraphics[width=\textwidth]{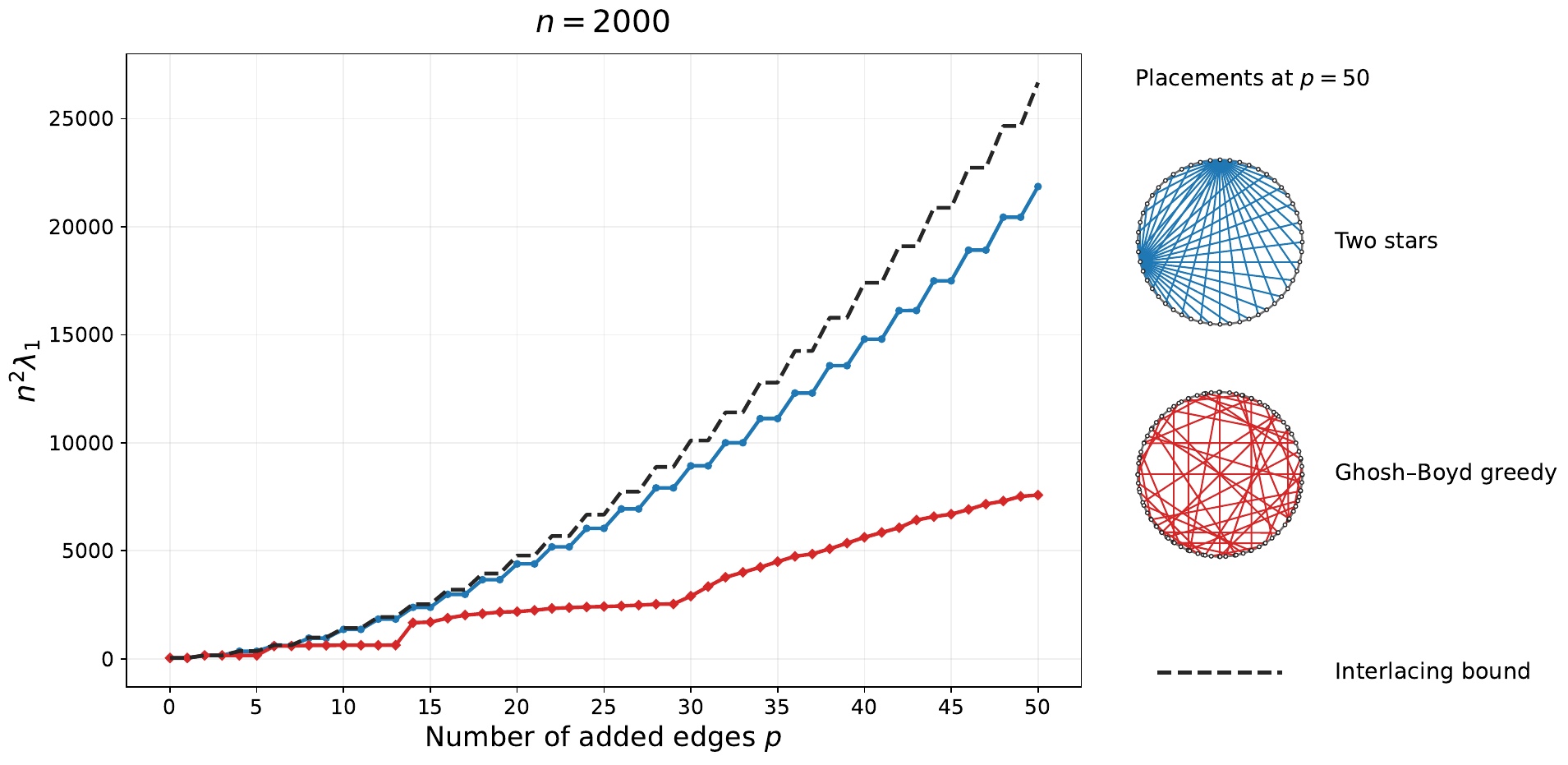}
    \caption{Comparison of the two-star construction and
    the greedy algorithm on $C_{2000}$.
    The diagrams show the placements for $p=50$.}
    \label{fig:greedy_comparison}
\end{figure}

Figure~\ref{fig:greedy_comparison} shows the scaled algebraic connectivity $n^2\lambda_1(G_n)$ for both constructions, together with the scaled interlacing bound.

The two-star construction closely follows the interlacing bound, in agreement with our theoretical estimates.
For $p=50$, it reaches approximately $82\%$ of the bound, while the greedy algorithm reaches $28\%$.
In this case, the two-star construction achieves almost three times the algebraic connectivity of the greedy construction.

When the algebraic connectivity is a multiple eigenvalue, the greedy algorithm may select different edges depending on the choice of Fiedler vector.
The figure shows one realization of the algorithm.

\section{Exact finite results for two and three edges}
For two edges the equal-spacing construction is globally optimal whenever $4\mid n$. Even then it falls strictly below the upper bound. With three edges, a different placement can attain the bound exactly.

\begin{theorem}\label{th:two}
Let $4\mid n$, $n\ge8$, and write $\mu_j=4\sin^2(\pi j/n)$. The unique maximizing pair, up to cycle symmetry, consists of two perpendicular diameters. Its value is $\lambda_*=2-2\cos\theta_*$, where $\theta_*$ is the unique solution of
\[
 \tan(n\theta_*/4)=-\sin\theta_*,\qquad 2\pi/n<\theta_*<4\pi/n.
\]
In particular $\lambda_*<\mu_2$ and $\mu_2-\lambda_*=128\pi^2/n^3+O(n^{-4})$.
\end{theorem}
\begin{proof}
Write $L=L_{C_n}$. For $\mu_1<\lambda=2-2\cos\theta<\mu_2$ let $R=(L-\lambda I)^{-1}$. At cyclic distance $d\le n/2$, the entry of $R$ is
\[
 g_d=-\frac{\cos((n/2-d)\theta)}{2\sin\theta\sin(n\theta/2)}.
\]
Indeed its periodic symmetric extension solves $2\cos\theta\,g_d-g_{d-1}-g_{d+1}=0$ away from zero and $2\cos\theta\,g_0-2g_1=1$. 
Thus an edge of length $d$ has
\[
 b_e^\top R b_e=2(g_0-g_d)=
 \frac{\cos((n/2-d)\theta)-\cos(n\theta/2)}{\sin\theta\sin(n\theta/2)}.
\]
The denominator is negative and $0\le(n/2-d)\theta<2\pi$. Hence the minimum over edges occurs exactly at $d=n/2$.

For a diameter $D$, $s(\lambda)=1+b_D^\top R b_D=1+\tan(n\theta/4)/\sin\theta$. It increases strictly since $s'(\lambda)=\|Rb_D\|^2$. Its limits at $\mu_1$ and $\mu_2$ are $-\infty$ and $1$. Its unique zero gives the asserted $\lambda_*$. At that value $1+b_e^\top Rb_e\ge0$ for every edge, with equality exactly for diameters.

Restrict $A_*=L-\lambda_*I$ to $\one^\perp$. It has two negative eigenvalues and is invertible. Put $B=[b_e\ b_f]$, $S=I+B^\top A_*^{-1}B$. The full resolvent agrees with this inverse on $\one^\perp$. Taking the two Schur complements of $\left[\begin{smallmatrix} A_*&B\\ B^\top&-I_2\end{smallmatrix}\right]$ gives
\[
 n_-(A_*+BB^\top)=n_+(S),\qquad
 \dim\ker(A_*+BB^\top)=\dim\ker S.
\]
Here $n_\pm$ count positive or negative eigenvalues. If the augmented gap is at least $\lambda_*$, then $S\preceq0$. Its diagonal entries are nonnegative by the edge inequality. Consequently $S=0$ and both edges are diameters.

After rotation write the diameters as $\{0,n/2\}$ and $\{r,r+n/2\}$, $0<r<n/2$. The off-diagonal entry of $S$ is $2(g_r-g_{n/2-r})$ with consistent orientations. It vanishes exactly when $\cos(r\theta_*)=\cos((n/2-r)\theta_*)$. The two angles are positive and their sum lies in $(\pi,2\pi)$, so equality forces $r=n/4$. Conversely, for $r=n/4$ we have $S=0$. The inertia identities give a positive semidefinite shifted operator with a two-dimensional kernel on $\one^\perp$. Hence the gap equals $\lambda_*$. Finally, for $k=2$ the two trees are single edges. On $K^\perp$ we have $L_H=2I$ and $Q=2I$, so $\rho_H=1$. Theorem~\ref{th:aligned} gives the stated correction.
\end{proof}

\begin{proposition}
Let $n=6m$, $m\ge1$. The diameters $\{0,3m\}$, $\{m,4m\}$, and $\{2m,5m\}$ attain $a_3(n)=\lambda_5(C_n)=4\sin^2(2\pi/n)$.
\end{proposition}
\begin{proof}
Set $\theta_0=2\pi/(3m)$. Apply Lemma~\ref{lem:reduce} to the six marks $jm$ and their matching of opposite pairs. In Fourier mode $s$ on the six marks, $0\le s<6$, the adjacency matrix has eigenvalue $2\cos(\pi s/3)$ and the matching Laplacian has eigenvalue $1-(-1)^s$. Thus the reduced eigenvalues are
\[
 2\cos(m\theta)-2\cos(\pi s/3)
 +(1-(-1)^s)\frac{\sin(m\theta)}{\sin\theta}.
\]
For even $s$, the mode $s=0$ has no zero in $(0,\theta_0]$. Modes $2$ and $4$ have their first zero at $\theta_0$. For odd $s$ each expression decreases strictly on $(0,\theta_0]$, by the monotonicity of the sine ratio used above (the ratio is constant for $m=1$). At $\theta_0$ the smallest odd-mode value is
\[
 -2+2\,\frac{\sin(2\pi/3)}{\sin(2\pi/(3m))}\ge0.
\]
Indeed the two sines agree for $m=1,2$, and for $m\ge3$ the denominator is smaller. Thus $\theta_0$ gives the first positive eigenvalue. Equation~\eqref{eq:U} proves global optimality.
\end{proof}

\bibliographystyle{elsarticle-num}
\bibliography{references}

\end{document}